\documentclass{amsart}
\usepackage{adjustbox,lipsum}
\usepackage{mathtools}
\usepackage{amsmath}
\usepackage{amssymb}
\usepackage[shortlabels]{enumitem}
\usepackage{colonequals}
\usepackage{tabu}
\usepackage{tikz-cd}
\usepackage{makecell}

\usepackage[
        colorlinks, citecolor=darkgreen,
        backref,
        pdfauthor={Samir Siksek},
]{hyperref}

\usepackage{comment}

\newcommand{\PP}{\mathbb{P}}
\newcommand{\Q}{\mathbb{Q}}

\newcommand{\Z}{\mathbb{Z}}

\newcommand{\cP}{\mathcal{P}}

\newcommand{\cL}{\mathcal{L}}

\newcommand{\OO}{\mathcal{O}}

\DeclareMathOperator{\ind}{ind}
\DeclareMathOperator{\Rad}{Rad}
\DeclareMathOperator{\Disc}{Disc}

\DeclareMathOperator{\Orb}{Orb}
\DeclareMathOperator{\genus}{genus}

\DeclareMathOperator{\divv}{div}

\DeclareMathOperator{\Gal}{Gal}

\renewcommand{\setminus}{-}

\newtheorem{thm}{Theorem}
\newtheorem*{theorem}{Theorem}
\newtheorem*{conjecture}{Conjecture}

\newtheorem{cor}[thm]{Corollary}

\theoremstyle{definition}

\newtheorem*{definition}{Definition}

\theoremstyle{remark}

\definecolor{darkgreen}{rgb}{0,0.5,0}

\begin{document}

\title[]{
New Algebraic Points on Curves II
}

\begin{abstract}
Let $C/\Q$ be a smooth projective absolutely irreducible curve of genus $\ge 2$. For a number field $L$, define the set of $L$-new points on $C$ as $C(L)_{\mathrm{new}} \colonequals\{P \in C(L) \; : \; \Q(P)=L\}$; this is the set of points on $C$ defined over $L$, but not over any strictly smaller subfield of $L$.  Let $n \ge 2$. In a recent paper, we conjectured that $C(L)_{\mathrm{new}}=\emptyset$ for $100\%$ of degree $n$ number fields $L$, when ordered by absolute discriminant. In this paper, we prove a general theorem that gives sufficient conditions for the conjecture to follow from the abc conjecture and Malle's conjecture. The following are corollaries of our theorem, under the assumption of the abc conjecture.
	\begin{itemize}
		\item Let $C/\Q$ be a hyperelliptic curve of genus $\geq 4$.
			Then $C(L)_{\mathrm{new}}=\emptyset$
			for $100\%$ of quadratic fields $L$.
		\item Let $C=X_0(N)$ with $N=22$, $28$ or $50$.
			Then $C(L)_{\mathrm{new}}=\emptyset$
			for $100\%$ of cubic fields $L$.
		\item  Let $C/\Q$ be the seventh Fermat curve $X^7+Y^7+Z^7=0$.
			Then $C(L)_{\mathrm{new}}=\emptyset$ for
			$100\%$ of sextic number fields $L$.
	\end{itemize}
\end{abstract}

\author{Maleeha Khawaja}

\address{Mathematics Institute\\
    University of Warwick\\
    CV4 7AL \\
    United Kingdom}

\email{maleeha.khawaja@warwick.ac.uk}

\author{Samir Siksek}

\address{Mathematics Institute\\
    University of Warwick\\
    CV4 7AL \\
    United Kingdom}

\email{s.siksek@warwick.ac.uk}

\date{\today}


\thanks{Khawaja is supported by an EPSRC Mathematical 
Sciences Postdoctoral Fellowship (UKRI4976)}

\maketitle

\section{Introduction}
In \cite{newpoints}, the authors formulated a statistical Diophantine
stability conjecture for curves of genus $\ge 2$ and provided extensive 
motivation and evidence for it. Further evidence has since been given by
Mocanu and \c{T}urca\c{s} \cite{MT}.
In this paper, we show
that certain cases of the conjecture follow from the abc conjecture and Malle's conjecture.

\medskip

To state the statistical Diophantine stability conjecture, we shall need
two definitions.
\begin{definition}
Let $C/\Q$ be a curve (by which we mean a smooth projective absolutely irreducible curve).
Let $L$ be a number field. We define the set of $L$-new points to be
	\[
		C(L)_{\mathrm{new}} \; = \; \{P \in C(L) \; : \; \Q(P)=L\}.
	\]
\end{definition}
This is the set of $L$-points that are not defined over any strictly smaller field.
The set of $L$-new points was originally introduced by Liu and Lorenzini \cite{LL}.

\begin{definition}
	Let $n \ge 2$.
	Let $G_1,\dotsc,G_r$ be transitive subgroups of $S_n$.
	By \textbf{the degree $n$ family $\cL$ with data $(G_1,\dotsc,G_r)$}
	we mean all degree $n$ extensions $L/\Q$ such that the following 
	condition holds.
		Write $\tilde{L}/\Q$ for the Galois closure 
			of $L/\Q$. Then
			$\Gal(\tilde{L}/\Q)$ 
	is isomorphic to one of $G_1,\dotsc,G_r$.
\end{definition}
We now state our conjecture, which first appears in \cite{newpoints}.
\begin{conjecture}[Statistical Diophantine Stability Conjecture]\label{conj:diostab}
Let $C/\Q$ be a curve of genus $\ge 2$.
Let $n \ge 2$ and let $\cL$ be a family of degree $n$ number fields.
Then, $C(L)_{\mathrm{new}}=\emptyset$
for $100\%$ of $L \in \cL$, when ordered by absolute discriminant.
\end{conjecture}
The idea of the conjecture is that in genus $\ge 2$, we almost never
acquire new points when looking over a family of number fields of fixed degree,
in contrast to the behaviour for genera $0$ and $1$.
In particular, we mention the following theorem of Mazur and Rubin \cite[Theorem 1.8]{MazurRubin}.
\begin{theorem}[Mazur and Rubin]
Let $C/\Q$ be a curve. Then the following are equivalent.
	\begin{itemize}
		\item $C(L)_{\mathrm{new}} \ne \emptyset$ for all but finitely many number fields $L/\Q$.
		\item $C$ is isomorphic to $\mathbb{P}^1$ over $\Q$.
	\end{itemize}
\end{theorem}

\medskip

Before stating our theorems, we state the abc conjecture, and Malle's conjecture.
\begin{conjecture}[abc conjecture, Masser--Oesterl\'e]
Let $\varepsilon>0$ be given. Let $a$, $b$, $c$ be coprime positive
integers satisfying $a+b=c$. Then, 
	\[
		c \ll_{\varepsilon} \Rad(abc)^{1+\varepsilon}.
	\]
\end{conjecture}
Here, for a positive integer $m$, the radical $\Rad(m)$
denotes the product of the distinct prime divisors of $m$.
We note that two independent proofs of the abc conjecture have been announced
recently. We refer the reader to the \texttt{Lean} verifications: \newline
\url{https://math.mit.edu/~drew/abc-lean} \quad
\url{https://math.mit.edu/~drew/abc}

\medskip

Given a group $G$ acting on a finite
set $\Omega$, and an element $\sigma \in G$,
we define the \textbf{index of $\sigma$} to be
\begin{equation}\label{eqn:index}
        \ind(\sigma,\Omega) := \# \Omega \, - \, \# \Orb(\sigma,\Omega)
\end{equation}
where $\Orb(\sigma,\Omega)$ is the set of orbits of $\sigma$
acting on $\Omega$. We define the \textbf{minimal index of $G$
acting on $\Omega$} by
\[
\ind(G,\Omega) := \min \{\ind(\sigma,\Omega) \; : \; \sigma \in G, \; \sigma \ne 1 \}.
\]
For $G \subseteq S_n$ we will write $\ind(G)$ for $\ind(G,\{1,\dotsc,n\})$.
Let $\cP$ be a partition of $\Omega$. We say that $\cP$ is $G$-stable if $\sigma(Y)=Y$
for all $Y \in \cP$. We say that the action of $G$ on $\Omega$ is \textbf{primitive}
if the only $G$-stable partitions of $\Omega$ are the trivial ones: $\{\Omega\}$ 
and $\{\{ \omega\} \; : \; \omega \in \Omega\}$. 
We say that a subgroup $G$ of $S_n$ is \textbf{primitive} if it acts primitively
on $\{1,\dotsc,n\}$. It is easy to check that any $2$-transitive group is primitive.
In particular $S_n$ (for $n \ge 2$) and $A_n$ (for $n \ge 3$) are primitive.

\medskip

\begin{conjecture}[Malle]
Let $n \ge 2$. Let $G \subseteq S_n$ be a non-trivial transitive subgroup.
	For $X>0$, write $N_G(X)$ for the set of number fields $L$
	of degree $n$, with Galois closure $\tilde{L}$ having
	Galois group isomorphic to $G$ as a permutation group, and such that
	$\lvert \Delta(\OO_L) \rvert \le X$. Then
	\[
		\# N_G(X) \; \sim \; c_G X^{1/\ind(G)} (\log{X})^{b(G)-1}
	\]
	where $c_G>0$ and $b(G) \ge 1$ is an integer.  
\end{conjecture}
Malle stated his conjecture in \cite{Malle1}, \cite{Malle2} (see
\cite{LS} for an updated version). Malle's conjecture
is known to be true for abelian number fields \cite[Theorem 1.2]{Wright},
and
for various families of number 
fields of small degree \cite{Bhargava},
\cite{Bhargava5}, \cite{CDO}, \cite{DavenportHeilbronn}.
 
 \medskip

We now state our results.
\begin{thm}\label{thm:primitive}
	Let $n \ge 2$. Let $F(T,Y) \in \Q[T,Y]$ have degree $n$ in $Y$,
	and suppose $F$ is irreducible over $\overline{\Q}$.
	Let $C/\Q$ be the smooth projective curve with plane affine model $F(T,Y)=0$.
	Let $\Delta_Y(F) \in \Q[T]$
be the discriminant of $F$ with respect to $Y$, and write this as
\[
        \Delta_Y(F) \; = \; f(T) \cdot h(T)^2
\]
where $f$, $h \in \Q[T]$ with $f$ squarefree. Suppose $\deg(f) \ge 7$ and let $D$ be the hyperelliptic curve $Y^2=f(T)$.
	Let $G$ be a primitive subgroup of $S_n$.
	Let $\cL$ be the set of all degree $n$ number fields
	$L/\Q$ with $\Gal(\tilde{L}/\Q) \cong G$. 
	Suppose 
	\begin{equation}\label{eqn:primitive}
		\genus(C) \; > \; n^2-n+1,  \qquad \genus(D) \; > \; \ind(G)+1.
	\end{equation}
	Assume the abc conjecture and Malle's conjecture. Then $C(L)_{\mathrm{new}}=\emptyset$
	for $100\%$ of $L \in \cL$, when ordered by absolute discriminant.
\end{thm}

\begin{cor}\label{cor:hyp}
	Let $C/\Q$ be a hyperelliptic curve
	of genus $\ge 4$. Assume the abc conjecture.
	Then $C(L)_{\mathrm{new}}=\emptyset$
	for $100\%$ of quadratic fields, when ordered by absolute
	discriminant.
\end{cor}
\begin{proof}
	As $C$ is hyperelliptic of genus $\ge 4$, we may write
	\[
		C \; : \; Y^2=f(T)
	\]
	where $f \in \Z[T]$ is squarefree, of degree $\ge 9$. 
	Let $F(T,Y)=Y^2-f(T)$. Then $C$ is a smooth projective
	curve with affine model $F(T,Y)=0$. We note that
	$\Delta_Y(F)=f(T) \cdot 2^2$. We apply Theorem~\ref{thm:primitive},
	with $n=2$ and $G=S_2$,
	taking $h(T)=2$, and noting that $D=C$.
	Observe that $\ind(G)=1$, thus the inequalities in
	\eqref{eqn:primitive} are satisfied. The corollary
	follows from Theorem~\ref{thm:primitive}; we do not 
	need to assume Malle's conjecture as it is already known
	to be true for $G$ abelian, thanks to a theorem of Wright
	\cite[Theorem 1.2]{Wright}.
\end{proof}

The following two corollaries are example applications of our more general
theorems; the computations needed to verify the hypotheses of  those
theorems were carried out in the computer algebra package \texttt{Magma}
\cite{Magma}.
\begin{cor}\label{cor:X0}
	Let $C=X_0(N)$ for $N=22$, $28$ or $50$ (these have genus $2$).  
Assume the abc conjecture.
	Then $C(L)_{\mathrm{new}}=\emptyset$
	for $100\%$ of cubic fields, when ordered by absolute
	discriminant.
\end{cor}

\begin{cor}\label{cor:Fermat}
Let $C$ be the seventh Fermat curve given by the model
\[
	C \; : \; X^7 + Y^7 + Z^7 = 0.
\]
Let $G$ be the group $C_2 \wr S_3 \subset S_6$. 
Let $\mathcal{L}$ be the family of degree six number 
	fields $L$ whose Galois closure $\tilde{L}/\Q$ has Galois group $G$.
	\begin{enumerate}[(I)]
	\item There are at most finitely many sextic points on $C$
	with Galois group $\ne G$.
	\item There are infinitely many number fields $L\in \mathcal{L}$ 
	such that $C(L)_{\mathrm{new}}\neq\emptyset$.
	\item Assume the abc conjecture. 
	Then $C(L)_{\mathrm{new}}=\emptyset$ 
	for $100\%$ of $L\in\mathcal{L}$, when ordered by absolute discriminant.
\end{enumerate}
\end{cor}
We note that Theorem~\ref{thm:primitive} and Corollaries~\ref{cor:hyp},~\ref{cor:X0}, and~\ref{cor:Fermat}
are consistent with the predictions of the statistical Diophantine stability conjecture.
We now state a result that does not explicitly prove cases of 
the conjecture but instead harmonises with it.

\begin{thm}\label{thm:primitive2}
	Let $n \ge 2$. Let $F(T,Y) \in \Q[T,Y]$ have degree $n$ in $Y$,
	and suppose $F$ is irreducible over $\overline{\Q}$.
	Let $C/\Q$ be the smooth projective curve with plane affine model $F(T,Y)=0$.
	Suppose
	\begin{equation}\label{eqn:primitive2}
		\genus(C) \; > \; n^2-n+1.
	\end{equation}
	Let $\Delta_Y(F) \in \Q[T]$
be the discriminant of $F$ with respect to $Y$, and write this as
\[
        \Delta_Y(F) \; = \; f(T) \cdot h(T)^2
\]
	where $f$, $h \in \Q[T]$ with $f$ squarefree. Suppose $\deg(f) \ge 7$.
	Let $\cL$ be the set of all degree $n$ primitive number fields
	$L/\Q$. Let
	\[
		\Disc(C,\cL) = \{ \lvert \Delta(\OO_L) \rvert \; : \; 
		\text{$L \in \cL$ and $C(L)_{\mathrm{new}} \ne \emptyset$}\}.
	\]
	Write
        \[
                \Disc(C,\cL,X) \; = \; \{ d \in \Disc(C,\cL) \; : \; d \le X \}.
        \]
	Assume the abc conjecture. Then, for any $\varepsilon >0$,
	as $X \rightarrow \infty$,
	\[
	\# \Disc(C,\cL,X) \; \ll_{F,\varepsilon} \; X^{1/(g-1)+\varepsilon}
	\]
	where $g$ is the genus of the curve $Y^2=f(T)$.
\end{thm}
We observe that as $\deg(f) \ge 7$, then $g \ge 3$, and so the set of 
absolute discriminants $\Disc(C,\cL)$ we obtain from new $\cL$-points
has density $0$ among the natural numbers.

\medskip

The paper is organised as follows. In Section~\ref{sec:single}
we state a theorem of Granville which bounds the rational points
on twists of a hyperelliptic curve, assuming the abc conjecture.
We use this to prove a theorem (Theorem~\ref{thm:sparse}) regarding
discriminants of degree $n$ number fields
arising from a family $F(T,Y)=0$ where $F \in \Q[T,Y]$
has degree $n$ in $Y$ and $T \in \Q$. We then state and prove
a theorem (Theorem~\ref{thm:sparse2}) which combines this
with Malle's conjecture. In Section~\ref{sec:primitive},
we combine the ideas from Section~\ref{sec:single} with
a powerful theorem of Vojta to deduce Theorems~\ref{thm:primitive} and~\ref{thm:primitive2}.
In Sections~\ref{sec:X0} and~\ref{sec:Fermat} we prove Corollaries~\ref{cor:X0} and~\ref{cor:Fermat}
respectively.

\medskip

We are grateful to George \c{T}urca\c{s} for suggesting several
improvements to a previous version of this paper.

\section{Application of the abc conjecture and Malle's conjecture}
\label{sec:single}



Let $C$ be a smooth projective absolutely irreducible curve over $\Q$,
and let $\varphi : C \rightarrow \PP^1$ be a morphism
of degree $n \ge 2$.
Then the curve $C$ 
possesses a plane affine (possibly singular) model
\[
	C \; : \; F(T,Y)=0
\]
where $F(T,Y) \in \Q[T,Y]$ has degree $n$ in $Y$, is irreducible over $\overline{\Q}$,
and where the morphism $\varphi$ is given by the map $(T,Y) \mapsto T$. 
Let $\Theta \subset \Q$ be the set of $t \in \Q$
such that $F(t,Y)$ is either reducible, or has degree $<n$.
Hilbert's irreducibility theorem asserts that $\Theta$
is contained in a thin set.
Thus $C$ has infinitely many degree $n$ points. For $t \in \Q \setminus \Theta$
we write $L_t$ for the degree $n$ number field defined by $F(t,Y)=0$,
and let $\Delta(\OO_{L_t})$ be the discriminant of the ring of integers
$\OO_{L_t}$ of $L_t$.  For $X>0$ we define
\[
N_\varphi(X) \; = \; \# \{ t \in \Q \setminus \Theta \; : \; \lvert \Delta(\OO_{L_t}) \rvert \le X \}.
\]
In this section we use the abc conjecture to show that $N_\varphi(X)$ is relatively small in certain cases.
In particular, when we fix the Galois group $G$, this is often smaller than the number of number
fields with Galois group $G$ predicted by Malle's conjecture.

\medskip

Let $\Delta_Y(F) \in \Q(T)$
be the discriminant of $F$ with respect to $Y$, and write this as
\[
	\Delta_Y(F) \; = \; f(T) \cdot h(T)^2
\]
where $f$, $h \in \Q[T]$, with $f$ squarefree. 

\begin{thm}\label{thm:sparse}
	Suppose $\deg(f) \ge 5$ and let $D$ be the 
hyperelliptic curve $Y^2=f(T)$. Assume the abc conjecture. Then, for any $\varepsilon>0$ we have
\[
N_\varphi(X) \; \ll_{f,\varepsilon} \; X^{1/(\genus(D)-1) \, + \, \varepsilon}.
\]
\end{thm}

In order to prove Theorem~\ref{thm:sparse}, we shall need a 
result of Granville~\cite[Theorem 1]{Granville} which we now state.

\begin{thm}[Granville]
        Let $\varepsilon>0$.
        Assume the abc conjecture.
        Let $f \in \Z[x]$ be without repeated roots.
        Let $g$ be the genus of the curve $C \; : \;  y^2=f(x)$ and suppose $g \ge 2$. For a non-zero squarefree
        integer $d$, write $C_d \; : \; d y^2 = f(x)$.
        The rational points on $C_d$ with $x$-coordinate $r/s$, with $\gcd(r,s)=1$, satisfy
        \[
                \max\{\lvert r\rvert,\lvert s \rvert\} \; \ll_{f,\varepsilon} \; \lvert d \rvert^{1/(2g-2) \, + \, \varepsilon} \, .
        \]
\end{thm}

\begin{proof}[Proof of Theorem~\ref{thm:sparse}]
Let $t \in \Q \setminus \Theta$, and write $t=r/s$ where $r$, $s$ are coprime integers.
We note that 
	\[
		\Delta(\OO_{L_t})/\Delta_Y(F(t,Y)) \; \in \; (\Q^\times)^2.
	\]
Thus
	\[
		\Delta(\OO_{L_t})/f(t) \; \in \; (\Q^\times)^2.
	\]
Write
\[
\Delta(\OO_{L_t}) = d_t c_t^2
\] 	
with $d_t$ a squarefree integer, and $c_t$ a positive integer. Thus,
\[
d_t/f(t) \; \in \; (\Q^\times)^2.
\]
	Let $c$ be a positive integer such that $c^2f(T) \in \Z[T]$.
	Applying Granville's theorem to $c^2 f(T)$ gives
\[
\max(\lvert r \rvert,\lvert s \rvert) \; \ll_{f,\varepsilon} \; \lvert d_t \rvert^{1/(2\genus(D)-2) \, + \, \varepsilon/2}.
\]
We note $\lvert d_t \rvert \le \lvert \Delta(\OO_{L_t}) \rvert$. 
	If $\lvert \Delta(\OO_{L_t}) \rvert \le X$, then 
\[
\max(\lvert r \rvert,\lvert s \rvert) \; \ll_{f,\varepsilon} \; X^{1/(2\genus(D)-2) \, + \, \varepsilon/2}.
\]
The theorem follows.
\end{proof}

Let $G$ be the Galois group of the polynomial $F(T,Y)$ considered as 
a polynomial in $Y$ with coefficients in $\Q(T)$, which we consider
as a transitive subgroup of $S_n$.
By Hilbert's irreducibility theorem there is a thin set $\Theta^\prime \subset \Q$ 
such that for $t \in \Q \setminus \Theta^\prime$, the polynomial $F(t,Y) \in
\Q[Y]$ is irreducible of degree $n$ with Galois group $G$. Let $\cL_G$ be the family
of degree $n$ number fields $L$ with Galois group $G$. It is natural
to expect that relatively few of these will arise from the equations $F(t,Y)=0$
for $t \in \Q \setminus \Theta^\prime$. In the following theorem we show, under some assumptions 
on $F(T,Y)$, that this follows from the abc conjecture and Malle's conjecture.
Here $\Theta \supseteq \Theta^\prime$ is as defined at the beginning of the section.
\begin{thm}\label{thm:sparse2}
Suppose $\deg(f) \ge 5$ and let $D$ be the 
hyperelliptic curve $Y^2=f(T)$. 
	Suppose $\genus(D) > \ind(G)+1$.
	Assume the abc conjecture and Malle's conjecture. 
Let 
	\[
		\cL_G(F) \; = \; \{ L \in \cL_G \; : \; \text{there is some $t \in \Q\setminus \Theta$
		such that $L \cong \Q[Y]/F(t,Y)$}\}.
	\]
Then,
	\[
		\lim_{X \rightarrow \infty}	\frac{\#\{L \in \cL_G(F) \; : \; \lvert \Disc(\OO_L) \rvert \le X\}}{\#\{L \in \cL_G \; : \; \lvert \Disc(\OO_L) \rvert \le X\}} \; = \; 0.
	\]
\end{thm}
\begin{proof}
We note that
	\[
		\#\{L \in \cL_G(F) \; : \; \lvert \Disc(\OO_L) \rvert \le X\} 
		\; \le \;  
N_\varphi(X) \; \ll_{F,\varepsilon} \; X^{1/(\genus(D)-1) \, + \, \varepsilon}
	\]
by Theorem~\ref{thm:sparse}. Moreover, by Malle's conjecture,
	\[
		\#\{L \in \cL_G \; : \; \lvert \Disc(\OO_L) \rvert \le X\} \; = \; \# N_G(X) \; \sim \; c_G X^{1/\ind(G)} (\log{X})^{b(G)-1}
	\]
	The theorem follows.
\end{proof}

\section{Proof of Theorems~\ref{thm:primitive} and ~\ref{thm:primitive2}}\label{sec:primitive}

We shall need the following theorem of Vojta \cite[Corollary 0.3]{Vojta}.
\begin{theorem}[Vojta]
	Let $C$ be a curve defined over a number field $K$. Let $n$ be a positive
	integer and let $\varphi : C \rightarrow \PP^1$ be a non-constant morphism
	defined over $K$. Suppose
	\begin{equation}\label{eqn:Vojta}
		\genus(C)-1 \; > \; (n-1) \cdot \deg(\varphi).
	\end{equation}
	Then the set
	\[
		\{ P \in C(\overline{K}) \; : \; \text{$[K(P):K] \le n$ and $K(\varphi(P))=K(P)$} \} 
	\]
	is finite.
\end{theorem}

\begin{proof}[Proof of Theorem~\ref{thm:primitive2}]
Let $C/\Q$ and $F(T,Y) \in \Q[T,Y]$ and $\cL$ be as in 
the statement of Theorem~\ref{thm:primitive2}. In particular
$F$ has degree $n$ in $Y$. Let $\varphi : C \rightarrow \PP^1$
be defined on the affine patch $F(T,Y)=0$ by $(T,Y) \mapsto T$;
this has degree $n$. Let $L \in \cL$. Thus $L$
is a primitive degree $n$ number field. Let 
$P \in C(L)_{\mathrm{new}}$. Then $\Q(P)=L$.
Moreover, $\Q(\varphi(P)) \subseteq L$,
and therefore, as $L$ is primitive, $\Q(\varphi(P))=\Q$ or $L$.
We note that assumption \eqref{eqn:primitive2}
implies \eqref{eqn:Vojta}.
It follows from Vojta's theorem that for all but
finitely many $L \in \cL$, any $(T,Y) \in C(L)_{\mathrm{new}}$
	satisfies $T \in \Q$.  Let $\Disc(C,\cL,X)$ be as in the statement 
	of Theorem~\ref{thm:primitive2}. 
Then,
	\[
		\# \Disc(C,\cL,X) \; \le \; N_\varphi(X)+\kappa
	\]
	where $\kappa$ is a constant, that can be taken as the number of fields $L \in \cL$
	such that $C(L)_{\mathrm{new}}$ contains a point not of the form $(T,Y)$ with $T \in \Q$.
	Thus, by Theorem~\ref{thm:sparse},
	\[
		\# \Disc(C,\cL,X) \; \ll_{F,\varepsilon} \; X^{1/(g-1)+\varepsilon} 
	\]
	where $g$ is the genus of the curve $Y^2=f(T)$. 
	The theorem follows.
\end{proof}

\begin{proof}[Proof of Theorem~\ref{thm:primitive}]
	As in the proof of Theorem~\ref{thm:primitive2}, 
	it follows from Vojta's theorem that,
	with finitely many exceptions, every $L \in \cL$
	for which $C(L)_{\mathrm{new}} \ne \emptyset$
	arises from an irreducible specialisation
	$F(t,Y)$ with $t \in \Q$. Thus, 
	\[
		\# \{L \in \cL \; : \; \lvert \Delta(\OO_L) \rvert \le X,
		\quad C(L)_{\mathrm{new}} \ne \emptyset\}
		\; \le \; N_\varphi(X) + \kappa
	\]
	for some constant $\kappa$. By Theorem~\ref{thm:sparse},
	\[
N_\varphi(X) \; \ll_{f,\varepsilon} \; X^{1/(\genus(D)-1) \, + \, \varepsilon}.
\]
By assumption, $\genus(D)-1 > \ind(G)$, and the theorem now follows
from Malle's conjecture.
\end{proof}

\section{Proof of Corollary~\ref{cor:X0}}\label{sec:X0}
We note in passing that Malle's conjecture is known to be true
for cubic fields \cite{DavenportHeilbronn}, \cite{Wright}, which is why it
does not appear among the assumptions for Corollary~\ref{cor:X0}.

In addition to Theorem~\ref{thm:sparse2}, 
we make use of the following result due to the authors \cite[Corollary 19]{newpoints}.
\begin{cor}\label{cor:sparsecubics}
Let $F(T,Y) \in \Q[T,Y]$ be irreducible and have degree $3$ in $Y$.
        Let $\Theta$ be the set of $t \in \Q$ such that $F(t,Y)$
        either has degree $<3$ or is reducible.
Let $\Delta_Y(F) \in \Q[T]$
be the discriminant of $F$ with respect to $Y$, and write this as
\[
        \Delta_Y(F) \; = \; f(T) \cdot h(T)^2
\]
where $f$, $h \in \Q[T]$ with $f$ squarefree.
Suppose $f$ has even degree. Let $G=\Gal(f)$. Suppose that there is an element $\sigma \in \Gal(f)$
	acting freely on the roots of $f$ (such an element is
	called a derangement). Let $\cL^\prime$ be the set of cubic fields
we obtain from $F(t,Y)=0$ with $t \in \Q \setminus \Theta$.
Then $0\%$ of cubic fields, ordered by discriminant,
belong to the family $\cL^\prime$.
\end{cor}
The three curves $X_0(22)$, $X_0(28)$, $X_0(50)$ have genus $2$. The Mordell--Weil
groups of their Jacobians were determined by Bruin and Najman \cite{BruinNajman},
\[
	J_0(22)(\Q) \cong (\Z/5\Z)^2, \quad
J_0(28)(\Q) \cong (\Z/6\Z)^2, \quad
J_0(50)(\Q) \cong \Z/15\Z.
\]
We give some details for the proof of Corollary~\ref{cor:X0} for $X_0(28)$;
the proofs for $X_0(22)$ and $X_0(50)$ are similar.
A model for $X_0(28)$ is given by
\[
	X_0(28) \; : \; y^2=4 x^6 - 12 x^5 + 25 x^4 - 30 x^3 + 25 x^2 - 12 x + 4;
\]
we write $g$ for the polynomial on the right-hand side.
Let 
\[
	P_0=\infty_{-}, \quad P_1=(1,-2), \quad P_2=(0,-2), \quad
	P_0^\prime=\infty_{+}, \quad P_1^\prime=(1,2), \quad P_2^\prime=(0,2)
\]
where $\infty_{\pm}$ denotes the point at infinity where $y/x^3$ takes the value $\pm 2$. 
These are the six rational points on $X_0(28)$.
Write
\[
D_1=P_1-P_0, \qquad D_2=P_2-P_0.
\]
Write $J=J_0(28)$ for the Jacobian of $X_0(28)$. Then,
\[
	J(\Q) \; = \; (\Z/6\Z) \cdot [D_1] \oplus (\Z/6\Z) \cdot [D_2].
\]
Let $Q$ be a cubic point on $X_0(28)$, and let $Q_1=Q$, $Q_2$, $Q_3$ be its 
Galois conjugates. Write $D=Q_1+Q_2+Q_3$. Then, $[D-3P_0] \in J(\Q)$. Thus,
$D \sim 3P_0+a_1 D_1+a_2 D_2$ for some $0 \le a_i \le 5$. Thus, $D=3P_0+a_1 D_1+a_2 D_2+\divv(f)$
where $f$ belongs to the Riemann--Roch space $L(3P_0+a_1 D_1+a_2 D_2)$. By Riemann--Roch, this
has dimension $2$, and we let $f_1$, $f_2$ be a $\Q$-basis. Since $\divv(f)=\divv(cf)$
for any $c \in \Q^\times$, we have $D=3P_0+a_1 D_1+a_2 D_2+\divv(t_1 f_1+t_2 f_2)$
with $(t_1:t_2) \in \PP^1(\Q)$. Thus, we have $36$ families of effective degree $3$
divisors on $X_0(28)$ parametrized by $\PP^1$. 
\begin{enumerate}[(A)]
	\item For $(a_1,a_2)=(1,4)$, $(2,3)$, $(2,4)$,
$(4,2)$, $(4,3)$, $(5,2)$, we obtain the six families of degree $3$
divisors $R+(x,\sqrt{g(x)})+(x,-\sqrt{g(x)})$
with $R$ being one of the six rational points on $X_0(28)$. These do not yield cubic points.
	\item For $(a_1,a_2)=(3,3)$, we find that the Galois group of the family
		$3P_0+3 D_1+3 D_2+\divv(t_1 f_1+t_2 f_2)$ is $A_3$. Since cyclic
		cubic fields have density $0$ among the cubic fields 
		(\cite{Cohn}, \cite{DavenportHeilbronn}), we can ignore this case
		for the purpose of proving Corollary~\ref{cor:X0}.
	\item For $(a_1,a_2)=(0,0)$, $(0,3)$, $(1,1)$, $(1,3)$, $(1,5)$, $(3,0)$, $(3,1)$, $(3,5)$,
		$(5,1)$, $(5,3)$, $(5,5)$ the family of cubic
		points we obtain satisfies the criterion of Corollary~\ref{cor:sparsecubics}.
		Thus, the cubic fields arising from these families are $0\%$
		of all cubic fields, ordered by discriminant.
	\item For the remaining $18$ pairs $(a_1,a_2)$ the family of cubic
		points we obtain satisfies the criterion of Theorem~\ref{thm:sparse2},
		with $G=S_3$, and so $0\%$ of cubic fields arise from this family,
		under the assumption of the abc conjecture. Here, we ignore elements of 
		these families with Galois group $A_3$, since as observed previously,
		these account for $0\%$ of cubic fields, ordered by discriminant.
\end{enumerate}

\medskip

For illustration, we give some more details for representative cases of (C) and (D).
Let $(a_1,a_2)=(0,0)$. We find that
\[
	f_1=1, \qquad f_2=y - 2x^3 + 3x^2 - 4x
\]
is a basis for $L(3P_0)$. Thus $D=3P_0+\divv(f_2+t f_1)$ for some $t \in \PP^1(\Q)$,
and so  $D$ is the divisor defined by the pair of equations
\[
	y^2=g(x), \qquad y=2x^3-3x^2+4x-t.
\]
Eliminating $y$, we obtain that $(t,x)$ satisfies $g(x)-(2x^3-3x^2+4x-t)^2=0$.
We find that $(t,x)$ is a solution to $F(T,Y)=0$ where
\[
	F(T,Y)=(4 T - 6) Y^3 + (-6 T + 9) Y^2 + (8 T - 12) Y - T^2 + 4.
\]
The discriminant of $F$ with respect to $Y$ is $f(T) \cdot h(T)^2$ where
\[
	f=-27 T^4 + 162 T^3 - 395 T^2 + 456 T - 288, \qquad h(T)=4T-6.
\]
We find that $f$ is irreducible of even degree $4$ and its Galois group is $V_4$,
which of course has a derangement. Thus, by Corollary~\ref{cor:sparsecubics}, $0\%$ of 
cubic fields arise from $F$.
We note that Theorem~\ref{thm:sparse2} is inapplicable as the degree of $f$ is $4$,
and so the genus of $D$ is $1$ which is smaller than $\ind(S_3)+1=2$.

\medskip

Finally we give some details for $(a_1,a_2)=(0,1)$. We find that the cubic points
corresponding to this case are parametrised by solutions to $F(T,Y)=0$
with $T$ rational, where
\[
	F(T,Y)=(16T^2 + 4T)Y^3 + (-38T^2 - 6T)Y^2 + (37T^2 - 1)Y - 12T^2 + 4T.
\]
The discriminant of $F$ with respect to $Y$ is $f(T) \cdot h(T)^2$ where $h=2$ and
\[
	f(T)=T(3T-1)(-2917 T^6 - 3277 T^5 - 2514 T^4 - 862 T^3 - 213 T^2 - 37 T - 4)
\]
where the polynomial in the final pair of brackets is irreducible. 
Since $f$ has  a rational root, its Galois group does not contain a derangement,
and so Corollary~\ref{cor:sparsecubics} is inapplicable.
However, $f$ has degree $8$, and the genus of $D$ is $3$
which is greater than $\ind(S_3)+1=2$. Thus, by Theorem~\ref{thm:sparse2},
assuming the abc conjecture, $0\%$ of cubic fields arise from this family.

\section{Proof of Corollary~\ref{cor:Fermat}}\label{sec:Fermat}
We prove Corollary~\ref{cor:Fermat}. 
Let $C/\Q$ be the degree $7$ Fermat curve,
\[
	C \; : \; X^7+Y^7+Z^7 \; = \; 0 .
\]
Tzermias \cite[Theorem 1]{Tzermias} determined all points on $C$ of degree $\le 5$. These are the five
points
\[
	\infty=(1:-1:0),~a=(-1:0:1),~b=(0:-1:1),~(\eta:\overline{\eta}:-1),~(\overline{\eta}:\eta:-1)
\]
where $\eta=(1+\sqrt{-3})/2$ and $\overline{\eta}=(1-\sqrt{-3})/2$.
We are interested in studying
the degree $6$ points on $C$.

Let $G$ be the group $C_2 \wr S_3$ viewed as a subgroup 
of $S_6$; we note that $G$ is a transitive subgroup of order $48$. 
Let $\mathcal{L}$ be the family of degree six number fields 
with Galois group $G$. 
We begin by proving part (II) of the corollary, i.e., 
proving the existence of infinitely many $L\in\mathcal{L}$ 
such that $C(L)_{\mathrm{new}}\neq\emptyset$. 
Consider the affine model of $C$ 
given by 
\[
C \; : \; x^7 + y^7 + 1 \; = \; 0.
\] 
Let $a=(-1,0)\in C(\Q)$. For $t \in \Q$, consider the line
$y=t(x+1)$. This intersects $C$ in seven points, counting multiplicities,
with $a$ being one of them. We find that the other six are of the form
$(x,t(x+1))$ where $x$ satisfies
\begin{multline}\label{eqn:intersection}
(t^7 + 1)x^6 + (6t^7 - 1)x^5 + (15t^7 + 1)x^4 \\
+ (20t^7 - 1)x^3 + (15t^7 + 1)x^2 + ( 6t^7 - 1)x + t^7 + 1 = 0.
\end{multline}
Write
\begin{multline*}
F= (T^7 + 1)Y^6 + ( 6T^7 - 1)Y^5 + (15T^7 + 1)Y^4 \\
+ ( 20T^7 - 1)Y^3 + (15T^7 + 1)Y^2 + ( 6T^7 - 1)Y + T^7 + 1.
\end{multline*}
Consider $F(T,Y)$ as a polynomial in $Y$ with coefficients in $\Q(T)$. 
Using \texttt{Magma},
we find that $F$ is irreducible and has Galois group $G$.  
Thus by Hilbert's irreducibility theorem, there is a thin set $\Theta^\prime \subset \Q$ 
such that for all $t\in \Q\setminus \Theta^\prime$, the polynomial $F(t,Y) \in \Q[Y]$
has Galois group $G$.
This completes the proof of (II).

As part of our proof of (I), we would like to show that the 
set of $t \in \Q$ such that $F(t,Y)$ has Galois group different from $G$
is finite. There are finitely many $t \in \Q$ such that $F(t,Y)$ has degree $<6$
or has repeated factors. Moreover, since $C$ has finitely many points of degree $\le 5$,
there are at most finitely many $t \in \Q$ such that $F(t,Y)$ is reducible.
Let $t \in \Q$ such that $F(t,Y)$ is irreducible of degree $6$. Then the Galois
group of $F(t,Y)$ is a transitive subgroup of $G$.
We would like to show that there are finitely many $t \in \Q$
such that $F(t,Y)$ is irreducible of degree $6$ but with Galois group strictly smaller than $G$.

Let $H$ be a maximal transitive subgroup of $G$. Let $\mathbb{M}/\Q(T)$ be the splitting field
of the polynomial $F$ considered as a polynomial in $Y$ over $\Q(T)$. 
Write $\mathbb{L}_H=\mathbb{M}^H$ for the fixed field of $H$. Then
$\mathbb{L}_H/\Q(T)$ is the function field of a curve $D_H/\Q$. Write $\psi_H : D_H \rightarrow \PP^1$
for the morphism corresponding to the function field extension $\mathbb{L}_H/\Q(T)$.
Let $t \in \Q$. Then it is a well-known consequence of the proof of Hilbert's irreducibility
theorem (e.g. \cite[Lemma 6.2]{single}) 
that the Galois group of $F(t,Y)$ is contained in $H$ if and only if $t \in \psi_H(D_H(\Q))$.
The group $G$ has, up to conjugacy, four maximal transitive subgroups having orders $12$, $24$, $24$, $24$.
Using \texttt{Magma} we wrote down the corresponding curve $D_H/\Q$ and found these to have
genera $12$, $3$, $6$, $10$. By Faltings' theorem \cite{Faltings}, 
$D_H(\Q)$ is finite for all four of these
subgroups. Thus for all but finitely many $t \in \Q$, the polynomial $F(t,Y)$ has Galois group $G$.

To complete the proof of the corollary we need the Mordell--Weil group of the Jacobian $J$
of the degree $7$ Fermat curve $C$. By a theorem of Tzermias \cite[Theorem 2]{Tzermias}
we know that 
\[
	J(\Q) \cong (\Z/2 \Z)^2 \times (\Z/7\Z)^2.
\]
By searching we found degree $0$ divisors $D_1$, $D_2$, $D_3$, $D_4$ on $C$ such that
\[
	J(\Q) = (\Z/2\Z)\cdot [D_1] \oplus (\Z/2\Z) \cdot [D_2] \oplus (\Z/7\Z) \cdot [D_3] 
	\oplus (\Z/7\Z) \cdot [D_4],
\]
where $[D_i]$ denotes the divisor class corresponding to $D_i$. 
Let $P$ be a degree $6$ point on $C$,
and let $R$ be the corresponding effective degree $6$ divisor formed by summing
the Galois conjugates of $P$. Then $[R-6 \infty] \in J(\Q)$. Thus,
$R$ is linearly equivalent to 
\[
	6\infty+s_1 D_1+s_2 D_2+s_3 D_3+s_4 D_4, \qquad s_1,s_2 \in \{0,1\}, \quad s_3,s_4 \in \{-3,\dotsc,3\}.
\]
Write $D(\mathbf{s})$ for this divisor, where $\mathbf{s}=(s_1,s_2,s_3,s_4)$. Then,
$R=D(\mathbf{s})+\divv(f)$ where $f \in L(D(\mathbf{s}))$; here $L(D(\mathbf{s}))$
is the Riemann--Roch space corresponding to the divisor $D(\mathbf{s})$
and $\divv(f)$ is the divisor of the function $f$. Note $f$ matters
only up to scaling by an element of $\Q^\times$. Using \texttt{Magma}
we computed $L(D(\mathbf{s}))$ for all $196$ possibilities of $\mathbf{s}$.
For all but three of them, we found $L(D(\mathbf{s}))$ has dimension $0$ or $1$
and thus corresponds to at most one effective degree $6$ divisor $R$. 
For the other three possibilities of $\mathbf{s}$ we can write
$L(D(\mathbf{s}))=\Q \cdot f_1 +\Q \cdot f_2$, where $f_1$, $f_2$
are elements of the function field $\Q(C)$ forming a basis for the
Riemann--Roch space. Thus, $R=D(\mathbf{s})+\divv(t_1 f_1+t_2 f_2)$,
for some $(t_1: t_2) \in \PP^1(\Q)$. This gives precisely the family of degree $6$
points we obtain from \eqref{eqn:intersection}, plus two other families.
The family \eqref{eqn:intersection} of degree $6$ points was obtained by intersecting lines
through $a$ with $C$. The other two families are obtained
similarly by intersecting lines through $b$ and through $\infty$ with $C$.
We note that $a$, $b$, $\infty$ form a single orbit
under the cyclic automorphism of the curve $(X:Y:Z) \mapsto (Y:Z:X)$.
Therefore the other two families yield degree $6$ points with Galois
group $G$, with at most finitely many exceptions. This completes the proof of part (I) 
of the corollary.

Finally we prove part (III) of the corollary. We find that the discriminant of the polynomial
$F$ with respect to $Y$ is
\[
	\Delta_Y(F) = f \cdot h^2, \qquad
	\begin{cases}
		f=-7(64 T^7+1),\\
	h=7^2 (27 T^7-1)(T^6 - T^5 + T^4 - T^3 + T^2 - T + 1)(T+1).
	\end{cases}
\]
Let $D$ be the hyperelliptic curve $Y^2=f(T)$. We note that this has genus $3$. Moreover,
$G$ contains transpositions, so $\ind(G)=1$. We apply Theorem~\ref{thm:sparse2}
to deduce that $0\%$ of $L \in \cL$ arise from the family \eqref{eqn:intersection};
we note Malle's conjecture for $G=C_2 \wr S_3$ has been established by 
Kl\"{u}ners \cite[Corollary 5.10]{Kluners}.
By symmetry, the same is true of the other two families. Thus $C(L)_\mathrm{new} = \emptyset$
for $100\%$ of $L \in \cL$ completing the proof.
\bibliographystyle{abbrv}
\bibliography{Primitive}
\end{document}